\documentclass[11pt,reqno]{amsart}
\usepackage[T1]{fontenc}
\usepackage[utf8]{inputenc}
\IfFileExists{lmodern.sty}{\usepackage{lmodern}%
  \IfFileExists{microtype.sty}{\usepackage{microtype}}{}}{}% microtype needs scalable fonts
\usepackage{amsmath,amssymb,amsthm}
\usepackage{enumitem}
\usepackage{xcolor}
\usepackage{cite}% sorts and compresses numerical citations: [2,5,8], [12--14]
\usepackage[colorlinks=true,linkcolor=blue!55!black,
            citecolor=blue!55!black,urlcolor=blue!55!black]{hyperref}

\newtheorem{theorem}{Theorem}[section]
\newtheorem{proposition}[theorem]{Proposition}
\newtheorem{lemma}[theorem]{Lemma}
\newtheorem{corollary}[theorem]{Corollary}
\theoremstyle{definition}
\newtheorem{definition}[theorem]{Definition}
\newtheorem{example}[theorem]{Example}
\theoremstyle{remark}
\newtheorem{remark}[theorem]{Remark}

\numberwithin{equation}{section}

\newcommand{\HH}{\mathbb{H}}
\newcommand{\RR}{\mathbb{R}}
\newcommand{\CC}{\mathbb{C}}
\newcommand{\NN}{\mathbb{N}}
\newcommand{\SSS}{\mathbb{S}}
\newcommand{\CJ}{\mathbb{C}_J}
\newcommand{\B}{\mathcal{B}}
\newcommand{\Rg}{\operatorname{ran}}
\newcommand{\Ker}{\ker}
\newcommand{\Nint}{\mathcal{N}}
\newcommand{\ind}{\operatorname{ind}}
\newcommand{\indH}{\operatorname{ind}_{\HH}}
\newcommand{\indC}{\operatorname{ind}_{\CJ}}
\newcommand{\asc}{\operatorname{asc}}
\newcommand{\dsc}{\operatorname{dsc}}
\newcommand{\sS}{\sigma_S}
\newcommand{\se}{\sigma_e^S}
\newcommand{\sW}{\sigma_W^S}
\newcommand{\sB}{\sigma_b^S}
\renewcommand{\Re}{\operatorname{Re}}
\hypersetup{pdftitle={Spectral mapping properties of the essential, Browder and Weyl S-spectra of quaternionic operators}}

\begin{document}

\title[Spectral mapping for essential $S$-spectra]{Spectral mapping properties of the essential,\texorpdfstring{\\}{ } Browder and Weyl \texorpdfstring{$S$}{S}-spectra of quaternionic operators}

\author{Hatem Baloudi}
\address{Department of Mathematics, Faculty of Sciences of Gafsa,
University of Gafsa, 2112 Zarroug, Tunisia}
\email{hatem.beloudi@gmail.com}

\author{Mohamed Ali Dbeibia}
\address{Departement of Mathematics Faculty of Sciences of Sfax, University of Sfax, Route de Soukra km 3.5, B.P. 1171, 3000 Sfax, Tunisia.}

\email{medalidbeibia@gmail.com}


\begin{abstract}
Let $T$ be a bounded right linear operator on a right quaternionic Banach space and let $f$ be an intrinsic slice hyperholomorphic function on a neighbourhood of the $S$-spectrum of $T$. We prove that the essential (Fredholm) $S$-spectrum and the Browder $S$-spectrum obey the spectral mapping theorem,
\[
\se(f(T))=f\big(\se(T)\big),\qquad \sB(f(T))=f\big(\sB(T)\big),
\]
whereas the Weyl $S$-spectrum only satisfies $\sW(f(T))\subseteq f(\sW(T))$, an inclusion which may be strict. Equality holds for the Weyl $S$-spectrum for every intrinsic $f$ if and only if the quaternionic index of the pseudo-resolvent $Q_q(T)$ does not change sign on the complement of the essential $S$-spectrum; this is the case, in particular, for normal operators on quaternionic Hilbert spaces. To our knowledge, spectral mapping properties of these spectra had previously been obtained only for special functions, namely the powers $f(q)=q^n$ on quaternionic Hilbert spaces and the inverse $f(q)=q^{-1}$ in quaternionic Banach algebras, or for self-adjoint operators. The proofs rest on a restriction-of-scalars principle: each of these $S$-spectra is completely determined by the corresponding spectrum of $T$ regarded as a complex linear operator on a single slice $\CJ$; moreover, for $q\in\CJ$ the quaternionic index of $Q_q(T)$ equals the complex index of $T-q$ on that slice.
\end{abstract}

\maketitle

% =====================================================================
\section{Introduction}
% =====================================================================

Since the introduction of the $S$-spectrum by Colombo and Sabadini, the spectral theory of quaternionic linear operators has been developed in a systematic way; see \cite{CSS11,CGK18} and the references therein. For a bounded right linear operator $T$ the relevant object is the pseudo-resolvent
\[
Q_q(T)=T^2-2\Re(q)\,T+|q|^2 I,\qquad q\in\HH,
\]
and the $S$-spectrum $\sS(T)$ is the set of quaternions $q$ for which $Q_q(T)$ is not invertible. Replacing invertibility by membership in the classes of Fredholm, Weyl or Browder operators, Muraleetharan and Thirulogasanthar introduced, for operators on right quaternionic Hilbert spaces, the essential (or Calkin) $S$-spectrum $\se(T)$ \cite{MT18} and the Weyl and Browder $S$-spectra $\sW(T)$, $\sB(T)$ \cite{MT19}; these spectra have since been studied by several authors, see e.g.\ \cite{BBJ22,Bal23,DK23,BJZ24,KD24,AJ25,AJ26,BDM26,Dbe26}.

For the $S$-spectrum itself, the spectral mapping theorem $\sS(f(T))=f(\sS(T))$ holds for every intrinsic slice hyperholomorphic function $f$ defined on a neighbourhood of $\sS(T)$ \cite{CSS11,CGK18,Gan20}; the restriction to intrinsic functions is natural, since they map every sphere $[q]$ onto the sphere $[f(q)]$ and therefore preserve axially symmetric sets. For normal operators on quaternionic Hilbert spaces, spectral mapping theorems for a continuous slice functional calculus were obtained in \cite{GMP13}. For the essential $S$-spectra, however, only partial results seem to be available. Baloudi, Belgacem and Jeribi proved that $\se(T^n)=(\se(T))^n$ for every bounded $T$ on a right quaternionic Hilbert space \cite[Thm.~4.9]{BBJ22}; Baloudi showed that, relative to a homomorphism of quaternionic Banach algebras, the Fredholm and Weyl $S$-spectra of the inverse of an invertible element are obtained by inversion \cite[Thm.~3.6]{Bal23}; spectral mapping properties of the essential, Weyl and Jeribi essential $S$-spectra were established for self-adjoint operators in \cite{DK23}, and for the Browder $S$-spectrum of self-adjoint operators and real polynomials in \cite[Thm.~4.8]{KD24}.

The purpose of this paper is to settle the general case. Our main result (Theorem~\ref{thm:main}) states that for every bounded right linear operator $T$ on a right quaternionic Banach space and every intrinsic slice hyperholomorphic function $f$ on a neighbourhood of $\sS(T)$,
\[
\se(f(T))=f\big(\se(T)\big),\qquad \sB(f(T))=f\big(\sB(T)\big),\qquad \sW(f(T))\subseteq f\big(\sW(T)\big).
\]
The last inclusion cannot be improved in general (Example~\ref{ex:strict}). More precisely, it is an equality for every intrinsic $f$ if and only if $\indH Q_q(T)$ does not change sign on $\HH\setminus\se(T)$, and it suffices to test polynomials with real coefficients (Theorem~\ref{thm:weyl}; for complex operators and polynomials, see \cite[Thm.~5]{HL97}); this covers all normal operators on quaternionic Hilbert spaces (Corollary~\ref{cor:normal}).

The method is a \emph{restriction-of-scalars} (or transfer) principle. Fix an imaginary unit $J$ and regard the quaternionic space $V$ as a complex Banach space $V_J$ over the slice $\CJ$. Every right linear operator $T$ is then $\CJ$-linear, and Gantner \cite[Thm.~3.2 and Def.~3.11]{Gan20} showed that $\sS(T)\cap\CJ$ coincides with the spectrum of $T$ on $V_J$ and that the intrinsic $S$-functional calculus coincides with the Riesz--Dunford calculus on $V_J$. The reduction of quaternionic problems to complex ones goes back to Viswanath \cite{Vis71} and Sharma and Coulson \cite{SC87}, who worked with the symplectic image of a quaternionic Hilbert space (see the remarks in \cite[\S2.3, after Thm.~2.52, and Remark~3.3]{Gan20}); Gantner explicitly proposes this correspondence as a tool for studying quaternionic operators \cite[\S7]{Gan20}. We complete this picture for essential spectra: using an antilinear conjugation $v\mapsto vK$ that commutes with every right linear operator, we show that
\[
\se(T)\cap\CJ=\sigma_e(T_J),\qquad \sB(T)\cap\CJ=\sigma_b(T_J),\qquad \sW(T)\cap\CJ=\sigma_w(T_J),
\]
and $\indH Q_q(T)=\indC(T_J-q)$ for $q\in\CJ\setminus\se(T)$ (Proposition~\ref{prop:slice}). The quaternionic statements then follow from the complex spectral mapping theorems of Gramsch and Lay \cite[Thms.~1, 2 and 4]{GL71} (Theorem~\ref{thm:GL}), together with the axial symmetry of all sets involved. Note that no left scalar multiplication on $V$ is needed, so that the results hold on arbitrary right quaternionic Banach spaces.

The paper is organised as follows. Section~\ref{sec:prelim} collects the background: intrinsic slice hyperholomorphic functions, the essential, Weyl and Browder $S$-spectra on right quaternionic Banach spaces, Gantner's description of the intrinsic $S$-functional calculus by restriction of scalars (Theorem~\ref{thm:gantner}), and the spectral mapping theorems of Gramsch and Lay for complex essential spectra (Theorem~\ref{thm:GL}). In Section~\ref{sec:slice} we compare the Fredholm properties of $Q_q(T)$ with those of $T_J-q$ and prove the slice formulas and the index formula stated above (Proposition~\ref{prop:slice}). Section~\ref{sec:mapping} contains the main result (Theorem~\ref{thm:main}) and some of its consequences (Corollary~\ref{cor:examples}), an example showing that the inclusion for the Weyl $S$-spectrum may be strict (Example~\ref{ex:strict}), the characterisation of equality in terms of the stable $S$-index (Theorem~\ref{thm:weyl}), and its application to normal operators (Corollary~\ref{cor:normal}).The decomposition lemma used in the proof of Theorem~\ref{thm:weyl} is proved in Appendix~\ref{app:decomp}.

% =====================================================================
\section{Preliminaries}\label{sec:prelim}
% =====================================================================

\subsection{Quaternions, slices and intrinsic functions}
Let $\HH$ be the skew field of quaternions $q=q_0+q_1i+q_2j+q_3k$, with $\Re(q)=q_0$, $\bar q=q_0-q_1i-q_2j-q_3k$ and $|q|^2=q\bar q$. The set of imaginary units
\[
\SSS=\{J\in\HH:\ J^2=-1\}
\]
is the unit sphere of purely imaginary quaternions. For $J\in\SSS$ the slice $\CJ=\{x+Jy:\ x,y\in\RR\}$ is a commutative subfield of $\HH$, isomorphic to $\CC$ via $x+Jy\mapsto x+iy$, and $\HH=\bigcup_{J\in\SSS}\CJ$. Every $q\in\HH$ can be written as $q=x+Iy$ with $x,y\in\RR$, $I\in\SSS$, and its sphere is
\[
[q]=\{x+Ly:\ L\in\SSS\}=\{hqh^{-1}:\ h\in\HH\setminus\{0\}\}.
\]
For every $J\in\SSS$ one has $[q]\cap\CJ=\{x+Jy,\ x-Jy\}$; in particular every sphere meets every slice.
\begin{definition}[{\cite[Def.~2.1.1]{CGK18}}]\label{def:axial}
A set $U\subseteq\HH$ is \emph{axially symmetric} if $[q]\subseteq U$ for every $q\in U$.
\end{definition}

Since every sphere meets every slice, an axially symmetric set $A\subseteq\HH$ satisfies
\begin{equation}\label{eq:axial}
A=\bigcup_{\lambda\in A\cap\CJ}[\lambda]\qquad\text{for every } J\in\SSS,
\end{equation}
so that two axially symmetric sets which have the same trace on one slice $\CJ$ coincide.

The following definition is that of \cite[Def.~2.1.2]{CGK18}, except that we explicitly require the functions $\alpha$ and $\beta$ to be of class $C^1$. This guarantees that the Cauchy--Riemann equations imply the holomorphy of the restrictions of $f$ to the slices $\CJ$, on which all our arguments rely. It is no loss of generality: for a function $f(x+Iy)=\alpha(x,y)+I\beta(x,y)$ with $\alpha,\beta$ real-valued and satisfying the compatibility condition below, the $C^1$ assumption together with the Cauchy--Riemann equations is equivalent to the holomorphy of the restriction of $f$ to one (equivalently, every) slice $\CJ$, and then $\alpha$ and $\beta$ are real analytic.

\begin{definition}\label{def:intrinsic}
Let $U\subseteq\HH$ be an axially symmetric open set and put $\mathcal U=\{(x,y)\in\RR^2:\ x+Iy\in U \text{ for all } I\in\SSS\}$. A function $f:U\to\HH$ is called an \emph{intrinsic slice hyperholomorphic function} if there are $C^1$ functions $\alpha,\beta:\mathcal U\to\RR$ such that
\[
f(x+Iy)=\alpha(x,y)+I\beta(x,y)\qquad\text{for all }(x,y)\in\mathcal U,\ I\in\SSS,
\]
which satisfy the compatibility condition
\[
\alpha(x,-y)=\alpha(x,y),\qquad \beta(x,-y)=-\beta(x,y),
\]
and the Cauchy--Riemann equations
\[
\frac{\partial\alpha}{\partial x}=\frac{\partial\beta}{\partial y},\qquad \frac{\partial\alpha}{\partial y}=-\frac{\partial\beta}{\partial x}.
\]
We denote by $\Nint(U)$ the set of intrinsic slice hyperholomorphic functions on $U$.
\end{definition}

For a compact axially symmetric set $K$, we denote by $\Nint(K)$ the set of functions belonging to $\Nint(U)$ for some axially symmetric open $U\supseteq K$. Polynomials and power series with real coefficients, the exponential and $q\mapsto q^{-1}$ on $\HH\setminus\{0\}$ are intrinsic. If $f\in\Nint(U)$ and $J\in\SSS$, the restriction
\[
f_J:=f|_{U\cap\CJ}:\ U\cap\CJ\to\CJ
\]
takes values in $\CJ$ and is holomorphic on the open set $U\cap\CJ\subseteq\CJ\cong\CC$.

\subsection{Right quaternionic Banach spaces and \texorpdfstring{$S$}{S}-spectra}
\begin{definition}[{\cite[Defs.~2.22 and 2.25]{Gan20}; see also \cite[\S2.3]{CGK18}}]\label{def:Banach}
A \emph{right quaternionic vector space} is an additive group $(V,+)$ endowed with a right scalar multiplication $V\times\HH\to V$, $(v,q)\mapsto vq$, such that
\[
(u+v)q=uq+vq,\qquad v(p+q)=vp+vq,\qquad v(pq)=(vp)q,\qquad v1=v
\]
for all $u,v\in V$ and $p,q\in\HH$. A \emph{right quaternionic Banach space} is a right quaternionic vector space $V$ endowed with a function $\|\cdot\|:V\to[0,\infty)$ such that, for all $u,v\in V$ and $q\in\HH$,
\[
\|v\|=0\iff v=0,\qquad \|u+v\|\le\|u\|+\|v\|,\qquad \|vq\|=\|v\|\,|q|,
\]
and such that $V$ is complete with respect to the metric $d(u,v)=\|u-v\|$.
\end{definition}

Restricting the scalars to $\RR$, a right quaternionic Banach space is in particular a real Banach space. We do not assume the existence of a left multiplication. We denote by $\B(V)$ the set of bounded right linear operators, i.e.\ bounded additive maps with $T(vq)=T(v)q$ \cite[Def.~2.31]{Gan20}; since $V$ is only right-sided, $\B(V)$ is a real Banach algebra on which no quaternionic scalar multiplication is defined \cite[Remark~2.33]{Gan20}. For $A\in\B(V)$ we write $\Ker(A)$ and $\Rg(A)$ for its kernel and range; both are right $\HH$-subspaces of $V$.

\begin{definition}[{\cite[Def.~3.1.7]{CGK18}}]\label{def:Sspectrum}
Let $T\in\B(V)$. For $q\in\HH$ put
\[
Q_q(T)=T^2-2\Re(q)T+|q|^2I,
\]
where $I$ is the identity operator on $V$. The \emph{$S$-resolvent set} and the \emph{$S$-spectrum} of $T$ are
\[
\rho_S(T)=\{q\in\HH:\ Q_q(T)\ \text{is invertible in }\B(V)\},\qquad \sS(T)=\HH\setminus\rho_S(T).
\]
\end{definition}

The operator $Q_q(T)$ belongs to $\B(V)$ and depends only on $\Re(q)$ and $|q|$, i.e.\ only on the sphere $[q]$. Since it involves only real scalars, it is defined on a one-sided space, and $\sS(T)$ is a nonempty compact axially symmetric subset of $\HH$; for two-sided spaces, see \cite{CSS11,CGK18}.

Fredholm, Weyl and Browder operators and the corresponding $S$-spectra were introduced by Muraleetharan and Thirulogasanthar for bounded right linear operators on a right quaternionic Hilbert space \cite{MT18}, \cite[Defs.~7.2 and 7.5]{MT19}. These notions only involve kernels, ranges, quotient spaces and the operator $Q_q(T)$, that is, the right linear structure of the space. They therefore make sense verbatim on a right quaternionic Banach space, and we use them in this generality.

\begin{definition}\label{def:operators}
Let $A\in\B(V)$.
\begin{enumerate}[label=\textup{(\roman*)}]
\item $A$ is \emph{Fredholm} if $\Ker(A)$ and $V/\Rg(A)$ are finite dimensional right $\HH$-vector spaces; its \emph{(quaternionic) index} is
\[
\indH(A)=\dim_\HH\Ker(A)-\dim_\HH V/\Rg(A).
\]
\item The \emph{ascent} and the \emph{descent} of $A$ are
\begin{align*}
\asc(A)&=\min\{n\ge 0:\ \Ker(A^n)=\Ker(A^{n+1})\},\\
\dsc(A)&=\min\{n\ge 0:\ \Rg(A^n)=\Rg(A^{n+1})\},
\end{align*}
with $\min\emptyset=\infty$.
\item A Fredholm operator $A$ is a \emph{Weyl operator} if $\indH(A)=0$, and a \emph{Browder operator} if $\asc(A)<\infty$ and $\dsc(A)<\infty$.
\end{enumerate}
\end{definition}

The same terminology is used for operators on complex Banach spaces, with complex dimensions \cite[Def.~3.1 and \S3.4]{Aie04}; the complex index is denoted by $\ind$, and by $\indC$ for operators on the space $V_J$ introduced below.

In the Hilbert setting, the essential and Weyl $S$-spectra were originally defined through the Calkin algebra and through compact perturbations, respectively, and then characterised in terms of $Q_q(T)$ \cite[Cor.~7.8]{MT18}, \cite[Thm.~6.6 and Prop.~6.8]{MT19}, while the Browder $S$-spectrum was defined directly in terms of $Q_q(T)$ \cite[Def.~7.12]{MT19}. On a right quaternionic Banach space we take these characterisations as definitions; Remark~\ref{rem:MT} below shows that nothing changes in the Hilbert case.

\begin{definition}\label{def:spectra}
For $T\in\B(V)$ we define the \emph{essential}, \emph{Weyl} and \emph{Browder} $S$-spectra by
\begin{align*}
\se(T)&=\{q\in\HH:\ Q_q(T)\ \text{is not Fredholm}\},\\
\sW(T)&=\{q\in\HH:\ Q_q(T)\ \text{is not a Weyl operator}\},\\
\sB(T)&=\{q\in\HH:\ Q_q(T)\ \text{is not a Browder operator}\}.
\end{align*}
\end{definition}

All three sets are axially symmetric, since $Q_q(T)$ only depends on $[q]$, and $\se(T)\subseteq\sW(T)\subseteq\sB(T)\subseteq\sS(T)$ (the middle inclusion follows from Lemma~\ref{lem:fredholm}(d) below and the fact that complex Browder operators have index zero).

\begin{remark}\label{rem:MT}
When $V$ is a separable right quaternionic Hilbert space equipped with a left multiplication, $\B(V)$ is a quaternionic two-sided Banach $C^*$-algebra \cite[Thm.~7.1]{MT18} and the essential $S$-spectrum was defined in \cite[Def.~7.6]{MT18} as the $S$-spectrum of the class of $T$ in the Calkin algebra; by the quaternionic Atkinson theorem \cite[Cor.~7.8]{MT18} it coincides with $\se(T)$ above. Likewise, the Weyl $S$-spectrum $\bigcap_{K}\sS(T+K)$ ($K$ compact) of \cite[Def.~6.1]{MT19} is characterised in \cite[Thm.~6.6 and Prop.~6.8]{MT19} as the set of $q$ for which $Q_q(T)$ is not a Weyl operator, and the Browder $S$-spectrum is defined in \cite[Def.~7.12]{MT19} exactly as the set $\sB(T)$; it coincides with $\bigcap_K\sS(T+K)$, where $K$ runs over the compact operators commuting with $T$ \cite[Thm.~4.1]{Dbe26}. Definition~\ref{def:spectra} only involves the right linear structure of $V$; in particular these spectra do not depend on the choice of a left multiplication.
\end{remark}

\subsection{Restriction of scalars and the intrinsic \texorpdfstring{$S$}{S}-functional calculus}
Fix $J\in\SSS$. Restricting the right scalar multiplication of $V$ to $\CJ$ turns $V$ into a complex Banach space, which we denote by $V_J$. Every $A\in\B(V)$ is $\CJ$-linear, hence defines an operator $A_J\in\B(V_J)$, with the same kernel, range and norm. For $\lambda\in\CJ$ we let $R_\lambda v=v\lambda$; then $R_\lambda$ is a scalar operator on $V_J$ (but $R_\lambda\notin\B(V)$ unless $\lambda\in\RR$), and we write
\[
A_J-\lambda:=A-R_\lambda\in\B(V_J).
\]
For a bounded $\CJ$-linear operator $B$ on $V_J$ we use the usual notation $\sigma(B)$, $\sigma_e(B)$, $\sigma_w(B)$ and $\sigma_b(B)$ for its spectrum and for its essential (Fredholm), Weyl and Browder spectra, the sets of $\lambda\in\CJ$ for which $B-\lambda$ is not invertible, not Fredholm, not Weyl and not Browder, respectively. Recall that $\lambda\notin\sigma_b(B)$ if and only if $\lambda\notin\sigma(B)$ or $\lambda$ is a pole of finite rank of the resolvent \cite[Remark~3.7(b),(c)]{Aie04}, and that Browder operators have index zero \cite[Thms.~3.3 and 3.4(iii)]{Aie04}.

For $T\in\B(V)$ and $f\in\Nint(\sS(T))$, the \emph{intrinsic $S$-functional calculus} of Gantner \cite{Gan20} defines an operator $f(T)\in\B(V)$ by a slice Cauchy integral which only involves the right multiplication of $V$. It is an algebra homomorphism and $f(T)$ commutes with every operator commuting with $T$ \cite[Lemma~3.12]{Gan20}; by Theorem~\ref{thm:gantner} below it agrees with the obvious definition on polynomials and convergent power series with real coefficients, and on two-sided spaces it coincides with the $S$-functional calculus of \cite{CSS11,CGK18} \cite[Thm.~3.7]{Gan20}. We shall use the following fundamental relation with complex operator theory.

\begin{theorem}[{Gantner \cite[Thm.~3.2 and Def.~3.11]{Gan20}}]\label{thm:gantner}
Let $T\in\B(V)$ and $J\in\SSS$. Then $\sigma(T_J)=\sS(T)\cap\CJ$, and for every $f\in\Nint(\sS(T))$
\[
\big(f(T)\big)_J=f_J(T_J),
\]
where $f_J(T_J)$ is given by the holomorphic (Riesz--Dunford) functional calculus of $T_J$ on $V_J$.
\end{theorem}

The first assertion is \cite[Thm.~3.2]{Gan20}. The second one is the content of \cite[Def.~3.11]{Gan20} and of the discussion following it: the intrinsic $S$-functional calculus on a one-sided space is defined by a Cauchy integral of the $\CJ$-linear resolvent $R_z(T;v)=Q_z(T)^{-1}(vz-Tv)$ of $T_J$, so that it coincides with the Riesz--Dunford calculus of $T_J$; on two-sided spaces this is \cite[Thm.~3.7 and Cor.~3.8]{Gan20}. The first assertion is reproved in Proposition~\ref{prop:slice}(i) below.

\subsection{Spectral mapping theorems for complex essential spectra}
Let $X$ be a complex Banach space and $B\in\B(X)$. In the notation of Gramsch and Lay \cite{GL71}, $\sigma_e(B)$ is the essential spectrum $\sigma_1(B)$ of Wolf, $\sigma_w(B)$ is the essential spectrum $\sigma_7(B)$ of Schechter, and $\sigma_b(B)$ is the essential spectrum $\sigma_8(B)$ of Browder. Indeed, the complement of $\sigma_8(B)$ consists of the points of $\rho(B)$ and of the poles of finite rank of the resolvent of $B$, and this is exactly the complement of $\sigma_b(B)$ by the characterisation of Browder operators recalled in the previous subsection.

\begin{theorem}[Gramsch--Lay]\label{thm:GL}
Let $B\in\B(X)$ and let $f$ be holomorphic on an open set $\Omega\supseteq\sigma(B)$ $($not necessarily connected, and with no restriction on the behaviour of $f$ on the components of $\Omega)$. Then:
\begin{enumerate}[label=\textup{(\alph*)}]
\item $\sigma_e(f(B))=f(\sigma_e(B))$ \cite[Thm.~1(b) and \S2]{GL71}, see also \cite[Cor.~3.61(i)]{Aie04};
\item $\sigma_b(f(B))=f(\sigma_b(B))$ \cite[Thm.~4]{GL71}, see also \cite[Thm.~3.70]{Aie04};
\item $\sigma_w(f(B))\subseteq f(\sigma_w(B))$ \cite[Thm.~2(b)]{GL71}, see also \cite[Thm.~3.63(ii)]{Aie04}, and the inclusion may be strict \cite[Example~3.3]{Ber70}.
\end{enumerate}
\end{theorem}

In \cite{GL71} these results are stated for functions $f$ that are \emph{locally holomorphic} on an open set containing $\sigma(B)$, which is exactly the class of functions admitted by the Riesz--Dunford calculus; in particular $f$ may be constant on some components of its domain. Versions of these theorems for closed operators with nonempty resolvent set can be found in \cite{GL71}, \cite{Nus70} and \cite{OM23}.

% =====================================================================
\section{Restriction of scalars and essential \texorpdfstring{$S$}{S}-spectra}\label{sec:slice}
% =====================================================================

Throughout this section $T\in\B(V)$ and $J\in\SSS$ are fixed, and we choose $K\in\SSS$ orthogonal to $J$, so that $JK=-KJ$. Then $\{1,J,K,KJ\}$ is a real basis of $\HH$, hence
\begin{equation}\label{eq:HCJ}
\HH=\CJ\oplus K\CJ,\qquad\text{and}\qquad zK=K\bar z\quad(z\in\CJ).
\end{equation}
The following lemma is a reformulation of {\cite[Prop.~3.1.1]{Coh95}}.
\begin{lemma}\label{lem:dim}
Let $W$ be a right $\HH$-vector space and let $W_J$ be the $\CJ$-vector space obtained by restriction of scalars. Then $\dim_{\CJ}W_J=2\dim_\HH W$; in particular $W$ is finite dimensional over $\HH$ if and only if $W_J$ is finite dimensional over $\CJ$.
\end{lemma}

\begin{proof}
This is the formula $[W:\CJ]=[W:\HH]\,[\HH:\CJ]_R$ of \cite[Prop.~3.1.1]{Coh95}, stated there when either side is finite, since $\HH$ is a right $\CJ$-vector space with basis $\{1,K\}$ by \eqref{eq:HCJ}. For the reader's convenience we give the short argument, which also covers the infinite dimensional case. Let $(e_\iota)_{\iota}$ be an $\HH$-basis of $W$. Writing every coefficient as $q=z+Kw$ with $z,w\in\CJ$ by \eqref{eq:HCJ}, we get $\sum e_\iota q_\iota=\sum e_\iota z_\iota+\sum (e_\iota K)w_\iota$, so $\{e_\iota, e_\iota K\}_\iota$ spans $W_J$. If $\sum e_\iota z_\iota+\sum(e_\iota K)w_\iota=0$, then $\sum e_\iota(z_\iota+Kw_\iota)=0$, hence $z_\iota+Kw_\iota=0$ and $z_\iota=w_\iota=0$ by \eqref{eq:HCJ}. Thus $\{e_\iota,e_\iota K\}_\iota$ is a $\CJ$-basis of $W_J$.
\end{proof}

\begin{lemma}\label{lem:fredholm}
Let $A\in\B(V)$. Then:
\begin{enumerate}[label=\textup{(\alph*)}]
\item $A$ is invertible in $\B(V)$ if and only if $A_J$ is invertible in $\B(V_J)$;
\item $A$ is Fredholm if and only if $A_J$ is Fredholm, and then $\indC(A_J)=2\indH(A)$;
\item $\asc(A_J)=\asc(A)$ and $\dsc(A_J)=\dsc(A)$;
\item $A$ is a Weyl $($resp.\ Browder$)$ operator if and only if $A_J$ is a Weyl $($resp.\ Browder$)$ operator.
\end{enumerate}
\end{lemma}

\begin{proof}
(a) For $q\in\HH$, $R_q\colon V\to V$, $R_qv=vq$ is additive and commutes with multiplication by real scalars, since $(vr)q=v(rq)=v(qr)=(vq)r$ for $r\in\RR$; it is $\CJ$-linear only if $q\in\CJ$, since for instance $R_K(vz)=vzK=(vK)\bar z=(R_Kv)\bar z$ for $z\in\CJ$ by \eqref{eq:HCJ}. By definition, an additive map $S\colon V\to V$ is right linear if and only if
\begin{equation}\label{eq:Rq}
SR_q=R_qS\qquad\text{for every } q\in\HH,
\end{equation}
an equality between real linear maps on $V$.

\emph{Step 1: $V_J$ is a complex Banach space.} The scalar multiplication of $V_J$ is the restriction $V\times\CJ\to V$, $(v,z)\mapsto vz$, of the right multiplication of $V$. The axioms of a right quaternionic vector space, restricted to scalars in $\CJ$, make $V_J$ a vector space over the field $\CJ$; since $\CJ$ is commutative, we have $(vw)z=v(wz)=v(zw)=(vz)w$ for $z,w\in\CJ$, so that no distinction between left and right scalars is needed. For $z\in\CJ$, the quaternionic modulus $|z|$ is the modulus of the complex number corresponding to $z$ under the isomorphism $\CJ\cong\CC$; hence the relation $\|vz\|=\|v\|\,|z|$ shows that $\|\cdot\|$ is a norm on the $\CJ$-vector space $V_J$. The metric $d(u,v)=\|u-v\|$ is the same as on $V$, so $V_J$ is complete. Thus $V_J$ is a complex Banach space.

\emph{Step 2: $\B(V)$ as a subset of $\B(V_J)$.} Since $V$ and $V_J$ carry the same norm, an additive map $S\colon V\to V$ is bounded on $V$ if and only if it is bounded on $V_J$, and in both cases its norm is $\sup_{\|v\|\le1}\|Sv\|$. If $A\in\B(V)$, then $A(vz)=A(v)z$ for every $z\in\CJ\subseteq\HH$; hence $A$ is $\CJ$-linear and bounded on $V_J$, that is, $A_J\in\B(V_J)$ and $\|A_J\|=\|A\|$. Conversely, an operator $S\in\B(V_J)$ satisfying \eqref{eq:Rq} is a bounded additive right linear map, that is, $S\in\B(V)$. Therefore, as sets of maps on $V$,
\begin{equation}\label{eq:BVJ}
\B(V)=\{S\in\B(V_J):\ S(vq)=S(v)q\ \text{for all } v\in V \text{ and } q\in\HH\}.
\end{equation}
Since $A_J$ is the same map as $A$, the map $A\mapsto A_J$ is the inclusion $\B(V)\hookrightarrow\B(V_J)$. In particular it is injective, isometric and real linear, $(AB)_J=A_JB_J$ for $A,B\in\B(V)$, and $I_J$ is the identity operator of $V_J$.

\emph{Step 3: if $A$ is invertible in $\B(V)$, then $A_J$ is invertible in $\B(V_J)$.} Let $B=A^{-1}\in\B(V)$, so that $AB=BA=I$. By Step~2, $B_J\in\B(V_J)$ and
\[
A_JB_J=(AB)_J=I_J,\qquad B_JA_J=(BA)_J=I_J .
\]
Hence $A_J$ is invertible in $\B(V_J)$ and $(A_J)^{-1}=(A^{-1})_J$.

\emph{Step 4: if $A_J$ is invertible in $\B(V_J)$, then $A$ is invertible in $\B(V)$.} Let $S\in\B(V_J)$ be such that $A_JS=SA_J=I_J$, that is,
\begin{equation}\label{eq:inv}
A(Sv)=v\quad\text{and}\quad S(Av)=v\qquad\text{for every } v\in V.
\end{equation}
The map $S$ is additive and bounded, since $S\in\B(V_J)$; we show that it is right linear. Let $v\in V$ and $q\in\HH$. Since $A$ is right linear, \eqref{eq:inv} gives
\[
A\big(S(v)q\big)=\big(A(Sv)\big)q=vq,
\]
and applying $S$ and using \eqref{eq:inv} once more, we obtain
\[
S(vq)=S\Big(A\big(S(v)q\big)\Big)=S(v)q .
\]
In operator form, using $AS=I$, $R_qA=AR_q$ and $SA=I$, this computation reads
\[
SR_q=SR_q(AS)=S(R_qA)S=S(AR_q)S=(SA)R_qS=R_qS .
\]
Hence $S$ is right linear, and $S\in\B(V)$ by \eqref{eq:BVJ}. Since $AS=SA=I$ as maps on $V$, the operator $A$ is invertible in $\B(V)$, with $A^{-1}=S$.

Steps 3 and 4 prove (a); moreover, $(A^{-1})_J=(A_J)^{-1}$ whenever either side exists.

(b) The kernel and range of $A$ and $A_J$ are the same sets, and $(V/\Rg(A))_J=V_J/\Rg(A_J)$. The claim follows from Lemma~\ref{lem:dim}. (Recall that a bounded operator with finite codimensional range on a complex Banach space has closed range; applied to $A_J$, this shows that the range of a quaternionic Fredholm operator is closed.)
(c) The ascent and descent are defined through the chains of sets $\Ker(A^n)$ and $\Rg(A^n)$, which are the same for $A$ and $A_J$.
(d) follows from (b) and (c).
\end{proof}

\begin{lemma}\label{lem:conj}
Define $C:V\to V$ by $Cv=vK$. Then $C$ is a real linear isometric bijection with $C^{-1}=-C$, it is antilinear on $V_J$, i.e.\ $C(vz)=(Cv)\bar z$ for $z\in\CJ$, and $CA=AC$ for every $A\in\B(V)$. Consequently, for every $A\in\B(V)$ and $\lambda\in\CJ$,
\begin{equation}\label{eq:conj}
C\,(A_J-\lambda)\,C^{-1}=A_J-\bar\lambda .
\end{equation}
In particular $A_J-\lambda$ and $A_J-\bar\lambda$ are simultaneously invertible, Fredholm, Weyl or Browder, $\indC(A_J-\lambda)=\indC(A_J-\bar\lambda)$, and the sets $\sigma(A_J)$, $\sigma_e(A_J)$, $\sigma_w(A_J)$, $\sigma_b(A_J)$ are invariant under $\lambda\mapsto\bar\lambda$.
\end{lemma}

\begin{proof}
We have $\|vK\|=\|v\|$, $C^2v=vK^2=-v$, $C(vz)=vzK=vK\bar z$ by \eqref{eq:HCJ}, and $A(vK)=A(v)K$ by right linearity. Hence, for $v\in V$,
\[
C(A_J-\lambda)v=(Av-v\lambda)K=A(vK)-vK\bar\lambda=(A_J-\bar\lambda)Cv,
\]
which is \eqref{eq:conj}. (The same map $v\mapsto vK$ is used in \cite[Thm.~3.2, formula (3.3)]{Gan20} to show that $\sigma(T_J)$ is symmetric with respect to the real axis.) An antilinear bijection maps $\CJ$-subspaces onto $\CJ$-subspaces of the same dimension and codimension; by \eqref{eq:conj}, $C$ maps $\Ker\big((A_J-\lambda)^n\big)$ onto $\Ker\big((A_J-\bar\lambda)^n\big)$ and $\Rg\big((A_J-\lambda)^n\big)$ onto $\Rg\big((A_J-\bar\lambda)^n\big)$ for every $n\ge 0$. This gives the remaining assertions.
\end{proof}

\begin{proposition}\label{prop:slice}
Let $T\in\B(V)$ and $J\in\SSS$. For $q\in\CJ$ we have the factorisation
\begin{equation}\label{eq:factor}
Q_q(T)_J=(T_J-q)(T_J-\bar q)=p_q(T_J),\qquad p_q(z)=z^2-2\Re(q)z+|q|^2,
\end{equation}
and
\begin{enumerate}[label=\textup{(\roman*)}]
\item $\sS(T)\cap\CJ=\sigma(T_J)$ \cite[Thm.~3.2]{Gan20};
\item $\se(T)\cap\CJ=\sigma_e(T_J)$;
\item $\sB(T)\cap\CJ=\sigma_b(T_J)$;
\item $\indH Q_q(T)=\indC(T_J-q)$ for every $q\in\CJ\setminus\se(T)$;
\item $\sW(T)\cap\CJ=\sigma_w(T_J)$.
\end{enumerate}
Consequently, for $\sigma_\ast\in\{\sigma,\sigma_e,\sigma_b,\sigma_w\}$ and the corresponding $S$-spectrum $\sigma_\ast^S\in\{\sS,\se,\sB,\sW\}$,
\[
\sigma_\ast^S(T)=\bigcup_{\lambda\in\sigma_\ast(T_J)}[\lambda].
\]
\end{proposition}

\begin{proof}
The operators $R_q$ and $R_{\bar q}$ commute with $T$ and with each other, and $R_qR_{\bar q}=|q|^2I$, $R_q+R_{\bar q}=2\Re(q)I$; this gives \eqref{eq:factor}.

(i)--(iii). Assertion (i) is \cite[Thm.~3.2]{Gan20}; we include its proof since the same argument gives (ii) and (iii). Let $\sigma_\ast\in\{\sigma,\sigma_e,\sigma_b\}$. These spectra satisfy the spectral mapping theorem for polynomials (classical for $\sigma$, Theorem~\ref{thm:GL} for $\sigma_e$ and $\sigma_b$). By Lemma~\ref{lem:fredholm} and \eqref{eq:factor},
\[
q\notin\sigma_\ast^S(T)\iff 0\notin\sigma_\ast\big(p_q(T_J)\big)=p_q\big(\sigma_\ast(T_J)\big)\iff q\notin\sigma_\ast(T_J)\ \text{and}\ \bar q\notin\sigma_\ast(T_J),
\]
since $q$ and $\bar q$ are the roots of $p_q$. By Lemma~\ref{lem:conj} the last condition is equivalent to $q\notin\sigma_\ast(T_J)$.

(iv) Let $q\in\CJ\setminus\se(T)$. By (ii) and Lemma~\ref{lem:conj}, $T_J-q$ and $T_J-\bar q$ are Fredholm. Using Lemma~\ref{lem:fredholm}(b), the additivity of the index and Lemma~\ref{lem:conj},
\[
2\indH Q_q(T)=\indC\big(Q_q(T)_J\big)=\indC(T_J-q)+\indC(T_J-\bar q)=2\indC(T_J-q).
\]

(v) By (ii) and (iv), $q\notin\sW(T)$ if and only if $q\notin\sigma_e(T_J)$ and $\indC(T_J-q)=0$, that is, $q\notin\sigma_w(T_J)$.

The last statement follows from (i)--(v), the axial symmetry of $\sigma_\ast^S(T)$ and \eqref{eq:axial}.
\end{proof}

\begin{remark}
Assertion (i) is part of Theorem~\ref{thm:gantner}. Assertions (ii)--(v) show that the essential $S$-spectra of a quaternionic operator are entirely encoded in the complex essential spectra of its restriction to one slice, and (iv) identifies the quaternionic index $\indH Q_q(T)$ with the complex index of $T_J-q$. For instance, if $U$ is the unilateral shift on $\ell^2(\NN;\HH)$ and $|q|<1$, then $\indH Q_q(U)=\indC(U_J-q)=-2=2\indH U$, since the cokernel of $U$ is a copy of $\HH$, which has dimension $2$ over $\CJ$.
\end{remark}

% =====================================================================
\section{Spectral mapping theorems}\label{sec:mapping}

% =====================================================================

\begin{lemma}[{cf.\ \cite[proof of Lemma~3.12(iii)]{Gan20}}]\label{lem:image}
Let $U\subseteq\HH$ be axially symmetric and open, $f\in\Nint(U)$ and $A\subseteq U$ axially symmetric. Then $f(A)$ is axially symmetric and $f(A)\cap\CJ=f_J(A\cap\CJ)$ for every $J\in\SSS$.
\end{lemma}

\begin{proof}
For $q=x+Iy\in U$ we have $f([q])=\{\alpha(x,y)+L\beta(x,y):\ L\in\SSS\}=[f(q)]$, so $f(A)$ is axially symmetric. Since $f$ maps $U\cap\CJ$ into $\CJ$, we have $f_J(A\cap\CJ)\subseteq f(A)\cap\CJ$. Conversely, let $p=f(q)\in\CJ$ with $q=x+Iy\in A$, $y\ge 0$, and put $q'=x+Jy\in[q]\cap\CJ\subseteq A\cap\CJ$. If $\beta(x,y)=0$, then $p=\alpha(x,y)=f(q')$. If $\beta(x,y)\ne0$, then $p=\alpha(x,y)+I\beta(x,y)\in\CJ$ forces $I=\pm J$, so that $q\in A\cap\CJ$ itself. In both cases $p\in f_J(A\cap\CJ)$.
\end{proof}

\begin{theorem}\label{thm:main}
Let $V$ be a right quaternionic Banach space, $T\in\B(V)$ and $f\in\Nint(\sS(T))$. Then
\begin{enumerate}[label=\textup{(\alph*)}]
\item $\se(f(T))=f\big(\se(T)\big)$;
\item $\sB(f(T))=f\big(\sB(T)\big)$;
\item $\sW(f(T))\subseteq f\big(\sW(T)\big)$.
\end{enumerate}
\end{theorem}

\begin{proof}
Let $f\in\Nint(U)$ with $U\supseteq\sS(T)$ axially symmetric and open, and fix $J\in\SSS$. Then $f_J$ is holomorphic on the open set $U\cap\CJ$ (see the comment after Definition~\ref{def:intrinsic}), which contains $\sigma(T_J)=\sS(T)\cap\CJ$, and $f(T)_J=f_J(T_J)$ by Theorem~\ref{thm:gantner}. Let $(\sigma_\ast,\sigma_\ast^S)$ be one of the pairs $(\sigma_e,\se)$, $(\sigma_b,\sB)$. Applying Proposition~\ref{prop:slice} to $f(T)$ and to $T$, Theorem~\ref{thm:GL}(a), (b) for the complex operator $T_J$, and Lemma~\ref{lem:image} (which applies since $\sigma_\ast^S(T)\subseteq\sS(T)\subseteq U$), we obtain
\[
\sigma_\ast^S(f(T))\cap\CJ=\sigma_\ast\big(f_J(T_J)\big)=f_J\big(\sigma_\ast(T_J)\big)=f_J\big(\sigma_\ast^S(T)\cap\CJ\big)=f\big(\sigma_\ast^S(T)\big)\cap\CJ .
\]
The set $\sigma_\ast^S(f(T))$ is axially symmetric (see the comment after Definition~\ref{def:spectra}), and so is $f(\sigma_\ast^S(T))$ by Lemma~\ref{lem:image}; by \eqref{eq:axial} they coincide. This proves (a) and (b). For (c) we argue in the same way, using the inclusion $\sigma_w(f_J(T_J))\subseteq f_J(\sigma_w(T_J))$ of Theorem~\ref{thm:GL}(c):
\[
\sW(f(T))\cap\CJ=\sigma_w\big(f_J(T_J)\big)\subseteq f_J\big(\sigma_w(T_J)\big)=f\big(\sW(T)\big)\cap\CJ,
\]
and conclude by \eqref{eq:axial}, since an inclusion between the traces on $\CJ$ of two axially symmetric sets implies the same inclusion between the sets.
\end{proof}

\begin{corollary}\label{cor:examples}
Let $T\in\B(V)$ and let $\sigma_\ast^S\in\{\se,\sB\}$.
\begin{enumerate}[label=\textup{(\alph*)}]
\item For every polynomial $P(q)=\sum_{k=0}^m a_kq^k$ with real coefficients, $\sigma_\ast^S(P(T))=P(\sigma_\ast^S(T))$. In particular $\sigma_\ast^S(T^n)=\big(\sigma_\ast^S(T)\big)^n$ for $n\ge1$, which for $\se$ recovers \cite[Thm.~4.9]{BBJ22}, proved there on right quaternionic Hilbert spaces.
\item If $T$ is invertible, then $\sigma_\ast^S(T^{-1})=\{q^{-1}:\ q\in\sigma_\ast^S(T)\}$; for $\se$ in the two-sided setting, see also \cite[Thm.~3.6]{Bal23}.
\item $\sigma_\ast^S(e^T)=\{e^q:\ q\in\sigma_\ast^S(T)\}$, where $e^T=\sum_{n\ge0}T^n/n!$.
\end{enumerate}
\end{corollary}

\begin{proof}
The functions $P$, $q\mapsto q^{-1}$ and $\exp$ are intrinsic; if $T$ is invertible, so is $Q_0(T)=T^2$, hence $\sS(T)\subseteq\HH\setminus\{0\}$. Since the calculus is multiplicative and agrees with polynomials and power series with real coefficients, $P(T)$, $T^{-1}$ and $e^T$ are the operators obtained from the functional calculus; apply Theorem~\ref{thm:main}.
\end{proof}

The inclusion in Theorem~\ref{thm:main}(c) is strict in general, as in the complex case \cite[Example~3.3]{Ber70}. The following example shows this in the quaternionic setting.

\begin{example}\label{ex:strict}
Let $H=\ell^2(\NN;\HH)$ with componentwise right multiplication, let $U$ be the unilateral shift, $U(x_0,x_1,\dots)=(0,x_0,x_1,\dots)$, and $U^*$ its adjoint (the backward shift). Then $U$ and $U^*$ are Fredholm with $\indH U=-1$ and $\indH U^*=1$, while $U-2I$ and $U^*+2I$ are invertible because $\|U\|=1$. On $V=H\oplus H$ consider
\[
T=U\oplus(U^*+2I),\qquad P(q)=q^2-2q .
\]
Since $Q_0(T)=T^2=U^2\oplus(U^*+2I)^2$ is Fredholm with index $-2$, we have $0\in\sW(T)$, hence $0=P(0)\in P(\sW(T))$. On the other hand
\[
P(T)=T(T-2I)=U(U-2I)\oplus(U^*+2I)U^*
\]
is Fredholm with index $(-1+0)+(0+1)=0$, so $Q_0(P(T))=P(T)^2$ is a Weyl operator and $0\notin\sW(P(T))$. Hence $\sW(P(T))\subsetneq P(\sW(T))$.
\end{example}

We now characterise the operators for which equality holds for the Weyl $S$-spectrum. In the complex case, the corresponding characterisation, for polynomials, is due to Harte and Lee \cite[Thm.~5]{HL97}.

\begin{definition}\label{def:stable}
An operator $T\in\B(V)$ is said to have \emph{stable $S$-index} if either
$\indH Q_q(T)\ge 0$ for all $q\in\HH\setminus\se(T)$, or
$\indH Q_q(T)\le 0$ for all $q\in\HH\setminus\se(T)$; equivalently,
$\indH Q_p(T)\cdot\indH Q_q(T)\ge 0$ for all $p,q\in\HH\setminus\se(T)$.
\end{definition}

By Proposition~\ref{prop:slice}(iv), $T$ has stable $S$-index if and only if, for some (equivalently, every) $J\in\SSS$, the complex operator $T_J$ has stable index, i.e.\ $\indC(T_J-\lambda)$ does not take both positive and negative values on $\CJ\setminus\sigma_e(T_J)$. For complex operators and polynomials $g$, Lemma~\ref{lem:stable} below follows from \cite[Thm.~5]{HL97} and Theorem~\ref{thm:GL}(c); we include a proof, which applies to arbitrary holomorphic functions $g$, possibly constant on some components of their domain. It relies on Lemma~\ref{lem:decomp}, a decomposition lemma proved in Appendix~\ref{app:decomp}.
 Moreover, the strategy of the proof of Theorem~\ref{thm:main} still applies to the Weyl $S$-spectrum: by Proposition~\ref{prop:slice}(v), Theorem~\ref{thm:gantner}, Lemma~\ref{lem:image} and \eqref{eq:axial}, the equality $\sW(f(T))=f(\sW(T))$ holds as soon as $\sigma_w(f_J(T_J))=f_J(\sigma_w(T_J))$ for one $J\in\SSS$. Thus, in order to characterise equality in Theorem~\ref{thm:main}(c), we need a purely complex statement: for an operator with stable index, the inclusion of Theorem~\ref{thm:GL}(c) is an equality. This is the content of the following lemma

We use the notation of Lemma~\ref{lem:decomp}. If $\mu\notin g(\sigma_e(B))$, then $X=X'\oplus X''$, where $X'$ is the finite dimensional range of the Riesz projection of $B$ associated with the part $\sigma'$ of $\sigma(B)$ lying in the components of $\Omega$ on which $g\equiv\mu$, and $B'$, $B''$ are the restrictions of $B$ to $X'$ and $X''$. Moreover,
\[
g(B)-\mu=0_{X'}\oplus h(B'')\prod_{i=1}^m(B''-\lambda_i)^{k_i},
\]
where $\lambda_1,\dots,\lambda_m$ are the zeros of $g-\mu$ in $\sigma(B)\setminus\sigma'$, with multiplicities $k_1,\dots,k_m$, and $h(B'')$ is invertible.
\begin{lemma}\label{lem:stable}
Let $X$ be a complex Banach space and $B\in\B(X)$ such that either $\ind(B-\lambda)\ge0$ for all $\lambda\in\CC\setminus\sigma_e(B)$, or $\ind(B-\lambda)\le0$ for all such $\lambda$. Then $\sigma_w(g(B))=g(\sigma_w(B))$ for every function $g$ holomorphic on an open set $\Omega\supseteq\sigma(B)$.
\end{lemma}

\begin{proof}
The inclusion ``$\subseteq$'' is Theorem~\ref{thm:GL}(c). Assume that $\lambda_0\in\sigma_w(B)$ and that $\mu:=g(\lambda_0)\notin\sigma_w(g(B))$. Then $g(B)-\mu$ is Fredholm, so $\mu\notin\sigma_e(g(B))=g(\sigma_e(B))$ by Theorem~\ref{thm:GL}(a), and Lemma~\ref{lem:decomp} applies to $g$ and $\mu$. Since $g(B)-\mu$ is a Weyl operator and $X'$ is finite dimensional, the operator $h(B'')\prod_i(B''-\lambda_i)^{k_i}$ is Weyl; as $h(B'')$ is invertible, $\sum_ik_i\ind(B''-\lambda_i)=0$, that is, $\sum_ik_i\ind(B-\lambda_i)=0$ by Lemma~\ref{lem:decomp}(d). These indices have the same sign by hypothesis, so they all vanish and each $B-\lambda_i$ is a Weyl operator. Finally, $\lambda_0\in\sigma(B)$ and $g(\lambda_0)=\mu$, so either $\lambda_0\in\sigma'$, and then $\lambda_0$ is a pole of finite rank, $B-\lambda_0$ is Browder and hence Weyl; or $\lambda_0\in\{\lambda_1,\dots,\lambda_m\}$ and $B-\lambda_0$ is Weyl. Both contradict $\lambda_0\in\sigma_w(B)$.
\end{proof}

\begin{theorem}\label{thm:weyl}
For $T\in\B(V)$ the following assertions are equivalent:
\begin{enumerate}[label=\textup{(\roman*)}]
\item $T$ has stable $S$-index;
\item $\sW(f(T))=f\big(\sW(T)\big)$ for every $f\in\Nint(\sS(T))$;
\item $\sW(P(T))=P\big(\sW(T)\big)$ for every polynomial $P$ with real coefficients.
\end{enumerate}
\end{theorem}

\begin{proof}
(i)$\Rightarrow$(ii). Fix $J\in\SSS$. By Proposition~\ref{prop:slice}(ii) and (iv), $\CJ\setminus\sigma_e(T_J)=\CJ\setminus\se(T)$ and $\indC(T_J-\lambda)=\indH Q_\lambda(T)$ there, so $T_J$ satisfies the hypothesis of Lemma~\ref{lem:stable}. Hence, as in the proof of Theorem~\ref{thm:main},
\[
\sW(f(T))\cap\CJ=\sigma_w\big(f_J(T_J)\big)=f_J\big(\sigma_w(T_J)\big)=f\big(\sW(T)\big)\cap\CJ,
\]
and the conclusion follows from axial symmetry.

(ii)$\Rightarrow$(iii) is clear, since polynomials with real coefficients are intrinsic.

(iii)$\Rightarrow$(i). Suppose that $T$ does not have stable $S$-index. Then there exist $p,q\in\HH\setminus\se(T)$ with $a:=\indH Q_p(T)>0$ and $-b:=\indH Q_q(T)<0$. Consider the polynomial with real coefficients
\[
P(x)=\big(x^2-2\Re(p)\,x+|p|^2\big)^{b}\,\big(x^2-2\Re(q)\,x+|q|^2\big)^{a}.
\]
Then $P(T)=Q_p(T)^b\,Q_q(T)^a$ is a product of Fredholm operators; by Lemma~\ref{lem:fredholm}(b) and the additivity of the complex index, the quaternionic index is additive, so $P(T)$ is Fredholm with $\indH P(T)=ba-ab=0$. Hence $Q_0(P(T))=P(T)^2$ is a Weyl operator, that is, $0\notin\sW(P(T))$. On the other hand, every quaternion satisfies $p^2-2\Re(p)\,p+|p|^2=0$, so $P(p)=0$, and $p\in\sW(T)$ because $\indH Q_p(T)=a\ne0$. Therefore $0\in P(\sW(T))\setminus\sW(P(T))$, which contradicts (iii).
\end{proof}

In Example~\ref{ex:strict}, $\indH Q_q(T)=-2$ on the spheres meeting the open unit disc of $\CJ$ and $\indH Q_q(T)=2$ on those meeting the open disc of centre $2$ and radius $1$; thus $T$ does not have stable $S$-index, in accordance with Theorem~\ref{thm:weyl}.

\begin{corollary}\label{cor:normal}
Let $V$ be a right quaternionic Hilbert space and let $T\in\B(V)$ be normal. Then $\sW(T)=\se(T)$ and, for every $f\in\Nint(\sS(T))$,
\[
\sW(f(T))=\se(f(T))=f\big(\se(T)\big)=f\big(\sW(T)\big).
\]
In particular this holds for self-adjoint operators.
\end{corollary}

\begin{proof}
For $q\in\HH$ the operator $A=Q_q(T)$ is normal, being a polynomial with real coefficients in the commuting operators $T$, $T^*$, with $A^*=Q_q(T^*)$. If $A$ is Fredholm, then $\|Ax\|=\|A^*x\|$ gives $\Ker(A)=\Ker(A^*)$, and since $\Rg(A)$ is closed, $V=\Rg(A)\oplus\Ker(A^*)$ (orthogonal decomposition in quaternionic Hilbert spaces, see \cite{GMP13}); thus $\dim_\HH V/\Rg(A)=\dim_\HH\Ker(A)$ and $\indH A=0$. Hence $\sW(T)=\se(T)$, $T$ has stable $S$-index, and Theorems~\ref{thm:main} and \ref{thm:weyl} apply.
\end{proof}

\begin{remark}
Theorem~\ref{thm:main}(b) holds for arbitrary bounded operators and arbitrary intrinsic functions; it contains the spectral mapping theorem for the Browder $S$-spectrum of self-adjoint operators and real polynomials of \cite[Thm.~4.8]{KD24}. Corollary~\ref{cor:normal} should be compared with the spectral mapping results of \cite{DK23} for the essential and Weyl $S$-spectra of self-adjoint operators; it applies to all normal operators and to all intrinsic functions. The equality $\sW(T)=\se(T)$ for normal $T$ is already observed in \cite[Remark~6.11(c)]{MT19}. In the complex case, the equality $\sigma_w=\sigma_e$ for normal operators and the resulting spectral mapping theorem for the Weyl spectrum are classical; see e.g.\ the introduction of \cite{LL96}. Finally, in the Hilbert space setting of Remark~\ref{rem:MT}, $\sB(T+K)=\sB(T)$ for every compact operator $K$ commuting with $T$ \cite[Thm.~4.2]{Dbe26}; combined with Theorem~\ref{thm:main}(b), this gives $\sB(f(T+K))=f(\sB(T))$ for every $f\in\Nint(\sS(T+K))$.
\end{remark}

% =====================================================================
\appendix
\section{A decomposition lemma}\label{app:decomp}
% =====================================================================

This appendix contains the decomposition lemma used in the proof of Lemma~\ref{lem:stable}.

\begin{lemma}[{cf.\ \cite[Thm.~1 and its proof]{GL71} and \cite[proof of Thm.~3.60 and Lemma~3.62]{Aie04}}]\label{lem:decomp}
Let $X$ be a complex Banach space, $B\in\B(X)$, $f$ holomorphic on an open set $\Omega\supseteq\sigma(B)$, and $\mu\in\CC$ such that $f-\mu$ has no zero on $\sigma_e(B)$. Let $\Omega'$ be the union of the components of $\Omega$ on which $f\equiv\mu$, let $\Omega''=\Omega\setminus\Omega'$, and put $\sigma'=\sigma(B)\cap\Omega'$, $\sigma''=\sigma(B)\cap\Omega''$. Then:
\begin{enumerate}[label=\textup{(\alph*)}]
\item $\sigma'$ is a finite set of poles of finite rank of $B$; in particular, the range $X'$ of the Riesz projection $P'$ of $B$ associated with $\sigma'$ is finite dimensional;
\item $f-\mu$ has finitely many zeros $\lambda_1,\dots,\lambda_m$ in $\sigma''$, with multiplicities $k_1,\dots,k_m$, and none of them lies in $\sigma_e(B)$;
\item with respect to $X=X'\oplus X''$, $X''=(I-P')X$, and $B=B'\oplus B''$,
\[
f(B)-\mu=0_{X'}\oplus h(B'')\prod_{i=1}^m(B''-\lambda_i)^{k_i},
\]
where $h$ is holomorphic on $\Omega''$ and $h(B'')$ is invertible;
\item for $i=1,\dots,m$, the operator $B-\lambda_i$ is Fredholm and $\ind(B-\lambda_i)=\ind(B''-\lambda_i)$.
\end{enumerate}
\end{lemma}

\begin{proof}
Since $\Omega'$ and $\Omega''$ are disjoint open sets covering $\sigma(B)$, the sets $\sigma'$ and $\sigma''$ are open and closed in $\sigma(B)$.

(a) Let $B'$ be the restriction of $B$ to $X'$, so that $\sigma(B')=\sigma'$. For every $\lambda\in\CC$ we have $B-\lambda=(B'-\lambda)\oplus(B''-\lambda)$, hence $B'-\lambda$ is Fredholm whenever $B-\lambda$ is, and $\sigma_e(B')\subseteq\sigma_e(B)\cap\sigma(B')=\sigma_e(B)\cap\sigma'$. This intersection is empty, because $f\equiv\mu$ on $\sigma'\subseteq\Omega'$ and $f-\mu$ has no zero on $\sigma_e(B)$. Since the essential spectrum of an operator on an infinite dimensional Banach space is nonempty (by Atkinson's theorem, it is the spectrum of the class of the operator in the Calkin algebra, which is then a nonzero unital Banach algebra), $X'$ is finite dimensional. Consequently $\sigma'=\sigma(B')$ is finite, each $\lambda\in\sigma'$ is an isolated point of $\sigma(B)$, and the range of the Riesz projection of $B$ at $\lambda$ is contained in $X'$; as $B-\lambda$ is nilpotent on this finite dimensional range, $\lambda$ is a pole of finite rank of $B$.

(b) The function $f-\mu$ vanishes identically on no component of $\Omega''$, so its zeros in the compact set $\sigma''$ are isolated, hence finite in number; by hypothesis none of them lies in $\sigma_e(B)$.

(c) We have $\sigma(B')=\sigma'$ and $\sigma(B'')=\sigma''$, and $f(B)=f(B')\oplus f(B'')$. Since $f\equiv\mu$ on $\Omega'\supseteq\sigma(B')$, $f(B')=\mu I_{X'}$. The function $h=(f-\mu)\prod_i(z-\lambda_i)^{-k_i}$ is holomorphic on $\Omega''$ and has no zero on $\sigma''$, so $h(B'')$ is invertible, and $f(B'')-\mu=h(B'')\prod_i(B''-\lambda_i)^{k_i}$ by multiplicativity of the calculus.

(d) We have $B-\lambda_i=(B'-\lambda_i)\oplus(B''-\lambda_i)$, where $B-\lambda_i$ is Fredholm by (b) and $B'-\lambda_i$ acts on the finite dimensional space $X'$, hence is Fredholm of index $0$. Therefore $B''-\lambda_i$ is Fredholm and $\ind(B-\lambda_i)=\ind(B''-\lambda_i)$.
\end{proof}

\begin{remark}
Lemma~\ref{lem:decomp} is an operator form of \cite[Thm.~1]{GL71}, which is reproduced in \cite[\S3.6]{Aie04}. Take the algebra $\B(X)$, the semigroup of Fredholm operators and the ideal of compact operators, and apply \cite[Thm.~1]{GL71} to $f-\mu$. Then (a) amounts to the assertion, in the proof of \cite[Thm.~1(a)]{GL71} (see also \cite[proof of Thm.~3.60]{Aie04}), that the spectral projection associated with the components on which $f\equiv\mu$ belongs to the ideal; (b) and the factorisation in (c) are the case, treated first in that proof, of a function vanishing identically on no component; and (c), (d) give the index formula of \cite[Thm.~1(c)]{GL71} (see also \cite[Lemma~3.62]{Aie04}):
\[
\ind(f(B)-\mu)=\sum_{i=1}^m k_i\,\ind(B-\lambda_i).
\]
\end{remark}
%\bmhead{Acknowledgements}
% ...

% =====================================================================

\end{document}